\documentclass[11pt]{article}
\usepackage{amsmath}
\usepackage{amsthm}
\usepackage{amssymb}
\usepackage{hyperref}
\hypersetup{hidelinks,
  pdftitle={Coalescing and Annihilating particles on a torus},
  pdfauthor={Alexander Povolotsky, Roger Tribe and Oleg Zaboronski}}
\newtheorem{theorem}{Theorem}
\newtheorem{lemma}[theorem]{Lemma}
\newtheorem{corollary}[theorem]{Corollary}

\newcommand{\R}{\mathbb{R}}
\newcommand{\C}{\mathbb{C}}
\newcommand{\M}{\mathbb{M}}
\newcommand{\T}{\mathbb{T}}
\newcommand{\I}{\mathbb{I}}
\newcommand{\Pp}{\mathbb{P}}

\newcommand{\Z}{\mathbb{Z}}

\newcommand{\E}{{\mathbb{E}}}
\newcommand{\N}{{\mathbb{N}}}

\newcommand{\K}{\mathbf{K}}

\newcommand{\bea}{\begin{eqnarray}}
\newcommand{\eea}{\end{eqnarray}}
\newcommand{\beast}{\begin{eqnarray*}}
\newcommand{\eeast}{\end{eqnarray*}}
\newcommand{\pf}{\operatorname{pf}}

\newcommand{\ind}{\I}
\begin{document}

\title{Coalescing and Annihilating particles on a torus.}

\date{}

\author{Alexander Povolotsky, Roger Tribe
and Oleg Zaboronski}

\maketitle
\begin{abstract}
The one-dimensional distribution for coalescing-annihilating Brownian motions on a ring
is a {\it bi-Pfaffian} point process for any deterministic initial conditions and $t>0$: the
$n$-point intensity $\rho^{(n)}_t$ is given by a convex linear
combination of {\it two} Pfaffians for any $n\in \N$, $t>0$.
As an illustration of the bi-Pfaffian structure we present an exact formula
for the distribution of
the last reaction time, a natural object of interest for finite reaction-diffusion systems.
As a further application of the uncovered structure we calculate the large time asymptotic
of the $2n$-point intensities in the annihilating case and derive
a Pfaffian expression for the unlabelled transition density of $2n$ non-intersecting Brownian
motions on the ring.
\end{abstract}

\section{Introduction and statement of results}

Consider particles moving on the circle
$\T=\R/\Z$ (the one-dimensional torus), identified with $[0,1)$, as independent standard Brownian
motions (with generator $\frac12\partial_x^2$) until two particles meet.
At each collision, independently of the past and of previous reactions,
the colliding pair annihilates with probability $\theta$ and coalesces into
one particle with probability $1-\theta$, where $\theta\in[0,1]$.
After a reaction, the remaining particles continue as independent Brownian
motions until the next collision. Starting from a finite configuration of
distinct points, almost surely there are no simultaneous multiple collisions,
and each reaction reduces the particle number by at least one. Thus the
construction requires only finitely many reactions and defines a Markov
process $(X_t:t\geq0)$ with values in $\M_s(\T)$, the space of finite
simple point measures on $\T$. We regard $X_t$ as the empirical measure
of the surviving particle positions at time $t$, with the post-reaction state taken at
a collision time. The cases $\theta=0$ and $\theta=1$ correspond to pure
coalescence and pure annihilation respectively.

The effect of periodic geometry on the exact solvability of one-dimensional
interacting particle systems has been studied extensively in the context of
the totally asymmetric simple exclusion process (TASEP); see, for example,
the work of Baik and Liu \cite{baikLiu2018,baikLiu2021}. Here we investigate
this question for reaction--diffusion systems, using a rather different
approach based on Markov duality.

On the real line, coalescing--annihilating Brownian motions with deterministic
initial conditions have Pfaffian correlation functions; see \cite{GPTZ}.
On the circle, the cyclic boundary condition changes the solution to the
spin-interval hierarchy. We obtain instead a formula for the $n$-point
intensities $\rho_t^{(n)}$ as a linear combination of two Pfaffians,
expressed through matrix-valued kernels
\[
\K_t^{\pm}:\T\times\T\longrightarrow M_{2\times2}(\R).
\]
A corresponding bi-Pfaffian structure for coalescing and annihilating
random walks on a periodic lattice is established in our companion paper
\cite{PTZring}.
We specify these matrix-valued kernels for $0\leq x\leq y<1$ as
follows. For $x<y$, both are in the \emph{derived form}, expressed in
terms of scalar kernels $K_t^{\pm}(x,y)$:
\begin{subequations}\label{derivedform}
\begin{equation}\label{derivedformoff}
\K_t^{\pm}(x,y)=\frac{1}{1+\theta}
\begin{pmatrix}
 K_t^{\pm}(x,y) & -\partial_yK_t^{\pm}(x,y)\\
 -\partial_xK_t^{\pm}(x,y) & \partial_x\partial_yK_t^{\pm}(x,y)
\end{pmatrix},\qquad x<y.
\end{equation}
On the diagonal, we define the blocks by
\begin{equation}\label{derivedformdiag}
\K_t^{\pm}(x,x)=\frac{1}{1+\theta}
\begin{pmatrix}
 0 & -\left.\partial_y K_t^{\pm}(x,y)\right|_{y=x+}\\
 \left.\partial_y K_t^{\pm}(x,y)\right|_{y=x+} & 0
\end{pmatrix}.
\end{equation}
\end{subequations}
For $x>y$, extend the kernels by skew-symmetry,
$\K_t^{\pm}(x,y)=-\K_t^{\pm}(y,x)^{\mathsf T}$.

The scalar kernels are expressed in terms of a single solution of a
two-dimensional heat equation. Write $\pi:\R\to\T$ for the projection
$\pi(x)=x\pmod{1}$. With a slight abuse of notation, we also use $\pi$
for the map assigning an arc of the circle to a pair of endpoints:
for $x\leq y\leq x+1$, let
\[
\pi(x,y):=\{\pi(z):x<z<y\}.
\]
Set
\[
V_{\R}^2=\{(x,y)\in\R^2:x<y<x+1\},\qquad \Phi:=(-\theta)^{X_0(\T)}.
\]
Let
\[
u:[0,\infty)\times V_{\R}^2\longrightarrow\R,
\qquad(t,(x,y))\longmapsto u(t,x,y),
\]
be the unique bounded classical solution of \eqref{upde}--\eqref{uIC},
periodic under $(x,y)\mapsto(x+1,y+1)$. We use the same notation for
its continuous extension to the boundary at positive times.
\begin{equation}\label{upde}
\left\{\begin{array}{rcll}
\partial_t u(t,x,y)&=&\frac12\Delta_{x,y}u(t,x,y)&\mbox{on $(0,\infty)\times V_{\R}^2$,}\\
u(t,x,x)&=&1&\mbox{for $x\in\R$, $t>0$,}\\
u(t,x,x+1)&=&\Phi&\mbox{for $x\in\R$, $t>0$.}
\end{array}\right.
\end{equation}
Here $u\in C^{1,2}((0,\infty)\times V_{\R}^2)$, and
$u(t,x,y)\to u(0,x,y)$ as $t\downarrow0$ for almost every
$(x,y)\in V_{\R}^2$, where
\begin{equation}\label{uIC}
u(0,x,y)=(-\theta)^{X_0(\pi(x,y))},\qquad (x,y)\in V_{\R}^2.
\end{equation}
We also write $u_t(x,y):=u(t,x,y)$ when treating $u$ as a family of
spatial functions, as in Section~\ref{prfs}. We use the convention
$0^k=\I(k=0)$; in particular, when $\theta=0$,
$(-\theta)^{X_0(\pi(x,y))}$ is the empty-interval indicator.

\begin{theorem}\label{t1}
Let $X_0\in\M_s(\T)$ be nonempty and deterministic. If $\theta<1$,
then for every $t>0$,
$n\geq1$, and distinct $x_1,\ldots,x_n\in\T$, the $n$-point
intensity is
\begin{equation}\label{rhoneqn}
\rho_t^{(n)}(x_1,\ldots,x_n)
=\frac{1+\Phi}{2}\,
\pf\left[\frac{\K_t^+(x_i,x_j)}{1+\Phi}\right]_{i,j=1}^n
+\frac{1-\Phi}{2}\,
\pf\left[\frac{\K_t^-(x_i,x_j)}{1-\Phi}\right]_{i,j=1}^n,
\end{equation}
where the Pfaffians are those of the $2n\times2n$ block matrices. The derived kernels are given by
\eqref{derivedformoff}, \eqref{derivedformdiag} and
\begin{equation}\label{KPMeqns}
K_t^{\pm}(x,y)=u(t,x,y)\pm u(t,y,x+1),\qquad 0\leq x<y<1,
\end{equation}
with $u$ solving \eqref{upde}--\eqref{uIC}.

If $\theta=1$, then
\[
\rho_t^{(n)}(x_1,\ldots,x_n)
=\pf\left[\K_t(x_i,x_j)\right]_{i,j=1}^n,
\]
where $\K_t$ is constructed from the scalar kernel
$K_t(x,y)=u(t,x,y)$ using the same derived form prescription
\eqref{derivedformoff} and \eqref{derivedformdiag}.
\end{theorem}

For $\theta<1$, formula \eqref{rhoneqn} expresses every $n$-point
intensity as a convex linear combination of two Pfaffians. We refer to
this property as the \emph{bi-Pfaffian structure}. It is important that
the individual Pfaffian expressions need not correspond to point
processes: the formula does not, in general, express $X_t$ as a mixture
of two Pfaffian point processes. Indeed, take $\theta=0$ and start
with one particle, whose density at time $t$ is $p_t(x)$. Then
$\Phi=0$ and
\[
K_t^+(x,y)=1,\qquad
K_t^-(x,y)=1-2\int_x^y p_t(z)\,dz.
\]
The plus functional has zero intensities of every positive order,
whereas the minus functional has one-point intensity $2p_t(x)$ and
vanishing two-point intensity. If the latter were a point-process law,
its total particle number $N$ would satisfy
$\E[N]=2$ and $\E[N(N-1)]=0$, which is impossible.

The two sectors suggest a relation to periodic and antiperiodic free
fermions on the circle, although we do not pursue a fermionic
construction here. The closest analogy we have found in the literature
is \cite{gernot}, where certain random-matrix partition functions
are expressed as linear combinations of determinants (see equations
(2.10), (2.11) and (3.4) therein).

\noindent
\textbf{Remarks.}
\begin{enumerate}
\item For random initial conditions we may average the conditional
intensities of Theorem~\ref{t1}, taking all positive-order intensities
to be zero on the event $X_0(\T)=0$. In general this averaging does
not preserve the bi-Pfaffian structure. For Poisson initial data with
a finite, nonzero, diffuse intensity measure $\mu$ on $\T$, however,
the two-Pfaffian formula \eqref{rhoneqn} holds for every
$\theta\in[0,1]$, with
\[
\Phi=\E[(-\theta)^{X_0(\T)}]=e^{-(1+\theta)\mu(\T)},\qquad
u_0(x,y)=e^{-(1+\theta)\mu(\pi(x,y))}.
\]
Independence of the counts on disjoint arcs gives the factorisation
used in Section~\ref{sec:mixed}, with $a(x)=e^{-(1+\theta)\mu([0,x))}$.
For $\theta=1$, the two Pfaffians in \eqref{rhoneqn} are the intensities
conditional on the initial number of particles being even and odd,
respectively.
For the special case $\mu(dx)=\lambda dx$,
the $\lambda\uparrow \infty$ limit of the process exists and is referred to as the maximal entrance
law.

\item Our derivation of the bi-Pfaffian structure for annihilating-coalescing Brownian
motions on $\T$ is based on Markov duality. The steps are very close to the derivation of the Pfaffian
structure for annihilating-coalescing Brownian motions on $\R$. As the latter admits
a straightforward extension to annihilating Brownian motions with pairwise immigration
and coalescing Brownian motions with branching, it is natural to conjecture that
the corresponding systems on the circle are also bi-Pfaffian.
\end{enumerate}

The rest of the paper is organised as follows. Applications of Theorem \ref{t1} are given in Section \ref{applic}.
Its proof is in Section \ref{prfs}; the direct continuous derivation of the
spin-interval heat equation is in Appendix~\ref{appc}. The algebraic
Pfaffian identity and the transition-density comparison are proved in
the other appendices.

\section{Applications}\label{applic}

\subsection{Distribution of the last reaction time}
For $t>0$ and $|\Phi|<1$, the bi-Pfaffian formula also yields a linear combination of Fredholm Pfaffians for the empty-interval probability $\Pp[X_t(I)=0]$, for any Borel set $I\subseteq\T$. Indeed, by \eqref{rhoneqn},
\bea\label{fpf}
\Pp[X_t(I)=0]= \E\left[(1-1)^{X_t(I)}\right]\nonumber\\
=\sum_{k=0}^\infty \frac{(-1)^k}{k!}
\E\left[\prod_{m=0}^{k-1}(X_t(I)-m)\right]=
\sum_{k=0}^\infty \frac{(-1)^k}{k!}\int_{I^k}\rho^{(k)}_t(x)dx\nonumber\\
=\frac{1+\Phi}{2}\sum_{k=0}^\infty \frac{(-1)^k}{k!}\int_{I^k}
\pf\left[\frac{\K_t^{+}(x_i,x_j)}{1+\Phi}\right]_{i,j=1}^k dx\nonumber\\
+\frac{1-\Phi}{2}\sum_{k=0}^\infty \frac{(-1)^k}{k!}\int_{I^k}
\pf\left[\frac{\K_t^{-}(x_i,x_j)}{1-\Phi}\right]_{i,j=1}^k dx\nonumber\\
=:\frac{1+\Phi}{2}\mbox{Pf}_I\left(J-\frac{\K_t^{+}}{(1+\Phi)}\right)
+\frac{1-\Phi}{2}\mbox{Pf}_I\left(J-\frac{\K_t^{-}}{(1-\Phi)}\right).
\eea
As in \cite{FTZ}, we use $\operatorname{Pf}_I(J-L)$ to denote the
Fredholm Pfaffian defined by the series in \eqref{fpf} with kernel $L$.
Boundedness of the matrix kernels for $t>0$ ensures absolute convergence.

Write $N_t=X_t(\T)$ and $I^c=\T\setminus I$. For deterministic initial
data with $N_0=M$, the factorial moment series in \eqref{fpf} terminates
at $k=M$ since $N_t\leq M$. The two Pfaffian series also terminate.
Indeed, for $s\in\R$ the spin identities \eqref{pfaffidentity} give
\[
\begin{aligned}
\operatorname{Pf}_I\!\left(J-\frac{s\K_t^\pm}{1\pm\Phi}\right)
&=\frac{1}{1\pm\Phi}\E\big[ (1-s)^{X_t(I)}\\
&\hspace{1.5cm}{}\pm(s-\theta)^{X_t(I)}
(-\theta)^{X_t(I^c)}\big].
\end{aligned}
\]
To see this, differentiate the two spin expectations in \eqref{pfaffidentity}
separately and shrink the intervals as in \eqref{eq:spin-to-density}.
Each selected particle contributes the opposite sign for the complementary
spin, while the remaining particles contribute $(-\theta)^{N_t-k}$.
Thus the $k$-point Pfaffian in each sector is the density of the
factorial moment measure weighted, on $\{N_t\geq k\}$, by
\[
\frac{1\pm(-1)^k(-\theta)^{N_t-k}}{1\pm\Phi}.
\]
The identity follows by the binomial theorem and Lemma~\ref{mart}
for the constant term. The right-hand side is a polynomial in $s$
of degree at most $M$. The identity also holds for the Poisson initial
conditions of Remark~1, since $N_t\leq N_0$ and $N_0$ has all exponential moments.

In particular, setting $s=1+\theta$ for $I=\pi(a,b)$, $0\leq a<b<1$,
recovers the spins of the arc and its complement, giving
\[
\operatorname{Pf}_I\!\left(J-\frac{(1+\theta)\K_t^\pm}{1\pm\Phi}\right)
=\frac{K_t^\pm(a,b)}{1\pm\Phi}.
\]

We apply \eqref{fpf} to the time of the last reaction,
$\sigma:=\inf\{t>0:N_t\in\{0,1\}\}$.

\begin{corollary}\label{cor2} Let $X_0$ be nonempty and deterministic, or Poisson with a finite,
nonzero, diffuse intensity measure. Suppose that $|\Phi|<1$. Then for $t>0$
the law of the last reaction time $\sigma$ is given by
\bea\label{cor2intst}
\Pp[\sigma\leq t]=\Pp[X_t(\T)=0]+
\int_0^1 \left.\partial_y\Pp[X_t(\pi(y,x+1))=0]\right|_{y=x+}\,dx,
\eea
where the empty interval probabilities can be expressed in terms of Fredholm Pfaffians
using (\ref{fpf}).
\end{corollary}
\noindent
\begin{proof}
Since $N_t$ is non-increasing,
$\Pp[\sigma\leq t]=\Pp[N_t=0]+\Pp[N_t=1]$.
The empty-interval differentiation argument of
\cite[Appendix~4.3]{TZ} gives the equality of measures in $x$
\[
\E\!\left[\ind\{N_t=1\}X_t(dx)\right]
=\left.\partial_y\Pp[X_t(\pi(y,x+1))=0]\right|_{y=x+}\,dx.
\]
Integrating over $\T$ and using \eqref{fpf} gives the result.
\end{proof}

\noindent
\textbf{Remarks.}
\begin{enumerate}
\item Even though we are not doing it here, various asymptotics concerning
the distribution of $\sigma$ such as the limit $t\ll 1$ can be found by exploiting Kac-Akhieser-type theorems
for Fredholm Pfaffians, see \cite{FTZ} for details.
\item Consider the purely coalescing system starting in the maximal entrance law, a
periodic analogue of the Arratia flow.
In this case the law of the last reaction time is well known
(see, for example, \cite[Section~4]{NT2015}).
The conclusion of Corollary~\ref{cor2} still holds, with the first
term on the right-hand side of \eqref{cor2intst} equal to zero.

We compute the empty-interval probability by strong duality.
Couple the forward and backward coalescing Brownian webs on the circle
so that forward and backward paths do not cross
\cite[Theorem~2.4]{CMT2019}. Start the forward paths from a fixed
countable dense set at time zero. For fixed $x<y<x+1$, almost surely
neither endpoint is occupied at time $t$. By non-crossing, the arc
$\pi(y,x+1)$ is empty at time $t$ if and only if its backward endpoints
coalesce by closing that arc within time $t$ (the \lq hard way\rq{}
as $y\downarrow x$). Indeed, if neither arc closes, the backward image
of the arc has positive length at time zero and contains a starting point.
If the complementary arc closes first, it is empty instead.
If the arc itself closes first, its backward image has shrunk to a point
which almost surely misses the countable starting set. Thus
\[
\Pp[X_t(\pi(y,x+1))=0]
=\Pp_{y,x+1}[\tau_0\leq t,\ \tau_0<\tau_1],
\]
where $\Pp_{y,x+1}$ is the law of two independent Brownian motions on $\R$
started at $y$ and $x+1$, with $x<y<x+1$, and $\tau_a$ is the first time their
separation reaches $a$, for $a=0,1$. Hence, by rotation invariance,
\[
\Pp[\sigma\leq t]=
\left.\frac{d}{dy}\Pp_{y,1}[\tau_0\leq t,\ \tau_0<\tau_1]\right|_{y=0+}.
\]
The scalar reduction following \eqref{fpf} gives the same empty-interval
probability. Indeed, at $\theta=0$ and $\Phi=0$ the two Fredholm
Pfaffians for $I=\pi(a,b)$ reduce to $K_t^\pm(a,b)$, whose average
is $u(t,a,b)$. This reduction passes to the maximal entrance law from
homogeneous Poisson data as $\lambda\to\infty$. At fixed $t>0$, heat
kernel smoothing in \eqref{upde} gives uniform convergence of the
kernels and the derivatives in \eqref{derivedform}. Hadamard's
inequality then gives a summable bound uniform in $\lambda$, allowing
passage to the limit in the series. See also
\cite[Remark~2 following Theorem~1]{FTZ} for the real-line case.
\end{enumerate}

\subsection{Annihilating Brownian motions on \texorpdfstring{$\T$}{the circle}: the large time asymptotics of the intensities}
We will concentrate on the large time asymptotics of the $2n$-point intensities for the
purely annihilating case ($\theta=1$). The results of Hobson and Werner \cite{hobson1996}
on non-colliding Brownian motions on the circle partly motivate
and simplify the analysis below.

To simplify the analysis further, we will assume that the initial number of particles is a.s. even.

There are two natural translation-invariant maximal entrance laws for annihilating
Brownian motions on $\T$: odd and even, see \cite{hammer} where the sensitivity of annihilating
processes to the choice of the
entrance law was emphasized. The even entrance law is obtained by placing $2N$ particles
equidistantly on $\T$ and taking the $N\rightarrow \infty$ limit of the corresponding law
of the annihilating process. The odd version is obtained by starting with $2N+1$ equally spaced particles.

We restrict our considerations to the even case only.

It is convenient to carry out the calculations in terms of a modified density
$\tilde{\rho}_t^{(2n)}$, defined as the density of a spin-weighted factorial moment measure:
\bea
\tilde{\rho}_t^{(2n)}(x)\prod_{k=1}^{2n}dx_k:=
\E\left[\prod_{k=1}^{n}(-1)^{X_t(x_{2k-1},x_{2k})}X_t(dx_{2k-1})X_t(dx_{2k})\right],
\eea
$t>0$, $0<x_1<x_2<\ldots<x_{2n}<1$. Formally, the modified density is obtained
by differentiating the $n$-interval duality function (\ref{dualityfn})  with respect to the endpoints
of all intervals,
\bea\label{moden}
\tilde{\rho}_t^{(2n)}(x)=\left(-\frac{1}{4}\right)^{n}\prod_{m=1}^{2n}\partial_{x_m}
\E\left[\prod_{k=1}^{n}(-1)^{X_t(x_{2k-1},x_{2k})}\right],
\eea
see \cite{TZ} for the proof.

For the initial condition corresponding to $2n$ particles started from the fixed deterministic
positions
$0<y_1<\ldots <y_{2n}<1$, the modified density $\tilde{\rho}_t^{(2n)}$ coincides with the {\em unlabelled} transition
density $Q^{(2n)}_t$ for
$2n$ non-colliding Brownian motions:
\bea\label{q2n}
\tilde{\rho}_t^{(2n)}(x)\prod_{k=1}^{2n}dx_k&:=&
\E_{y_1,\ldots,y_{2n}}\left[\prod_{k=1}^{n}(-1)^{X_t(x_{2k-1},x_{2k})}X_t(dx_{2k-1})X_t(dx_{2k})\right]\nonumber\\&=&
\E_{y_1,\ldots,y_{2n}}\left[\prod_{k=1}^{2n}X_t(dx_{k})\right]=:Q^{(2n)}_t(x|y)
\prod_{k=1}^{2n}dx_k,
\eea
where the second step uses that the total number of particles cannot exceed $2n$
at any time $t\geq 0$ a.s. The unlabelled transition density is the Lebesgue
density for the event that Brownian motions starting in positions $0<y_1<y_2<\ldots<y_{2n}<1$ end up at $0<x_1<\ldots<x_{2n}<1$ without colliding. On the real line or an interval
the unlabelled transition density coincides with the standard transition density, as the
non-collision implies that the Brownian motion starting at $y_i$ must finish at $x_i$ for
all $i$'s. On a circle there are $2n$ possibilities labelled by all cyclic permutations of the indices:
$x_i\rightarrow y_{1+((i+k-1)\bmod 2n)},~1\leq i \leq 2n$, where $0\leq k\leq 2n-1$.
The formula (\ref{q2n}) is the key for deriving the Pfaffian expression for the transition density below.

For an even initial law, the modified density and the ordinary intensity satisfy
\bea\label{rrest}
\rho_t^{(2n)}(x)=\tilde{\rho}_t^{(2n)}(x)+R_t^{(2n)}(x),
\eea
where, as an inequality between densities,
\[
0\leq R_t^{(2n)}(x)\leq
2\int_{\T^2}\rho_t^{(2n+2)}(x,y_1,y_2)\,dy_1\,dy_2.
\]
We next bound the intensity by that of non-colliding Brownian motions. Suppose
first that $X_0$ is deterministic, with $M$ distinct initial positions
$y_1,\ldots,y_M$. A set of $2m$ particles surviving at time $t$ must be
traceable to a subset of $2m$ initial particles whose paths have not
intersected one another. Summing over all possible subsets (the elementary
union bound) gives, for $t\geq1$,
\[
\rho_t^{(2m)}(x)
\leq\sum_{\substack{I\subseteq\{1,\ldots,M\}\\|I|=2m}}
Q_t^{(2m)}(x\mid y_I)
\leq C_m e^{-\lambda_0(2m)t}\Delta_{2m}(x),
\qquad
\Delta_{2m}(x):=\prod_{i<j}^{2m}|\sin\pi(x_i-x_j)|,
\]
where
\[
\lambda_0(k)=\frac{\pi^2}{6}k(k^2-1),\qquad
C_m=D_m\binom{M}{2m},
\]
and $D_m$ is independent of the initial configuration. Here the pointwise
bound on $Q_t^{(2m)}$ follows from parts (ii)--(iii) of the main theorem of
\cite{hobson1996}, after rescaling to a circle of length one: the
Fourier eigenfunction expansion in (ii) consists of antisymmetric alternants,
each divisible by the Vandermonde factor $\Delta_{2m}$; the quotients have
at most polynomial growth in the Fourier frequencies. Absolute convergence
for $t\geq1$ and the principal eigenvalue in (iii) then give a uniform
constant $D_m$.

For the even maximal entrance law, fix any $s>0$ and condition on $X_s$.
The same bound holds for $t\geq s+1$ with
\[
C_m=D_m e^{\lambda_0(2m)s}
\E\!\left[\binom{X_s(\T)}{2m}\right]<\infty.
\]
The finiteness follows from bounded positive-time correlation kernels.
Since $|\sin\pi z|\leq1$, the preceding estimates and \eqref{rrest} imply,
for either initial law and all sufficiently large $t$,
\bea\label{estrmod}
0\leq R_t^{(2n)}(x)
\leq 2C_{n+1}e^{-\lambda_0(2n+2)t}\Delta_{2n}(x).
\eea
In particular, for the even maximal entrance law, the
positive leading term in \eqref{step101} and the spectral gap
$\lambda_0(2n+2)-\lambda_0(2n)=\pi^2(2n+1)^2$ yield
\[
\frac{\rho_t^{(2n)}(x)}{\tilde{\rho}_t^{(2n)}(x)}
=1+O_n\bigl(e^{-\pi^2(2n+1)^2t}\bigr)
\]
for pairwise distinct $x_1,\ldots,x_{2n}$.

To find explicit formulae for Pfaffian kernels one needs an
expression for the Dirichlet Green's function of (\ref{upde}). This can be found
in \cite{hobson1996}, see the statement (ii) from their main theorem specialized to $n=2$:
\bea\label{wh}
q_t^{(2)}(x|y)=\frac{1}{2}\sum_{k \in (\Z^2)^r} e^{-\frac{k_1^2+k_2^2}{2}\pi^2 t}
\left(e^{i\pi k_1(x_1-y_1)} e^{i\pi k_2(x_2-y_2)} -
e^{i\pi k_1(x_1-y_2)} e^{i\pi k_2(x_2-y_1)}
\right),
\eea
where $ x,y\in V_\R^2,~t>0,$ and $(\Z^2)^r=\{k=(k_1,k_2)\in \Z^2:
k_1-k_2=0\mbox{ mod}~2\}$.
Notice the arguments of $q^{(2)}$ are rescaled
diffusively to account for the fact that the circumference of the circle in the current paper
is $1$ rather than $2\pi$.
For $\Phi=1$, both Dirichlet boundary values in \eqref{upde} are equal to one. Hence
\bea\label{qsol}
u_t(x_1,x_2)=1+\int_{F_2}dy_1dy_2 q_t^{(2)}(x_1,x_2\mid y_1,y_2)(u_0(y_1,y_2)-1),~t>0, (x_1,x_2)\in V_\R^2,
\eea
where $F_2:=\{(y_1,y_2)\in V_\R^2: 0<y_1<1, y_1<y_2<y_1+1\}$ is the fundamental
domain for the symmetry group $(x,y)\mapsto (x+k,y+k), k \in \Z,$ acting on $V_\R^2$.

For the equally spaced even configurations, the initial spins
$(-1)^{X_0(\pi(x,y))}$ converge weak-* to zero in $L^\infty(F_2)$.
Indeed, away from initial particle positions the spin is the product
of two alternating square waves, one in each variable, with zero mean
and increasing frequency. It suffices to test first against products
of one-variable functions and then use boundedness and density.
By \eqref{qsol}, the limiting kernel is obtained by taking $u_0=0$ in
the interior of $V_\R^2$.
The result is
\bea
u_t(x_1,x_2)=1-2\sum_{k\in 2\Z+1} e^{-\pi^2 k^2 t}\frac{\sin \pi k(x_2-x_1)}{\pi k},
t>0, (x_1,x_2)\in V_\R^2.
\eea
Substituting this answer into the Pfaffian expression for the expectation of the
duality function given in Lemma \ref{pfafflemma} and differentiating with
respect to all arguments using (\ref{moden}) one finds
\bea\label{step100}
\tilde{\rho}_t^{(2n)}(x)=\left(-\frac{1}{4}\right)^{n}\pf (\phi_t(x_i-x_j),1\leq i,j\leq 2n),
\eea
where $\phi_t(x-y)=\partial_x\partial_y u_t(x,y)$.
Writing $z_j=e^{i\pi x_j}$, differentiation of the Fourier series for $u_t$
gives the following absolutely convergent series
\beast
\phi_t(x_k-x_\ell)=2\pi i\sum_{m=0}^{\infty}
(2m+1)e^{-\pi^2(2m+1)^2t}
\left[(z_\ell\bar z_k)^{2m+1}-(z_k\bar z_\ell)^{2m+1}\right].
\eeast
For $m\geq0$ put
\[
\alpha_m(t):=(2m+1)e^{-\pi^2(2m+1)^2t},\qquad
v_m:=(z_j^{-(2m+1)})_{j=1}^{2n},\qquad
w_m:=(z_j^{2m+1})_{j=1}^{2n}.
\]
Thus the skew-symmetric matrix $\phi_t=(\phi_t(x_i-x_j))_{i,j=1}^{2n}$
has the representation
\[
\phi_t=2\pi i\sum_{m\geq0}\alpha_m(t)
(v_mw_m^{\mathsf T}-w_mv_m^{\mathsf T}).
\]
By the Pfaffian minor-summation formula
\cite{IshikawaWakayama}, applied first to finite truncations and then
by absolute convergence,
\bea\label{matlemma}
\pf(\phi_t)
&=&(2\pi i)^n\sum_{0\leq m_1<\cdots<m_n}
\left(\prod_{r=1}^n\alpha_{m_r}(t)\right)
\det\bigl[v_{m_1},w_{m_1},\ldots,v_{m_n},w_{m_n}\bigr].
\eea
The leading contribution comes from $m_r=r-1$, $1\leq r\leq n$.
For these consecutive frequencies, rearranging the columns and using the
Vandermonde determinant gives
\[
\det\bigl[v_0,w_0,\ldots,v_{n-1},w_{n-1}\bigr]
=(2i)^{n(2n-1)}\prod_{k<\ell}^{2n}\sin\pi(x_\ell-x_k).
\]
For any other index set $m_1<\cdots<m_n$, the determinant is divisible
by this Vandermonde factor; its quotient is a symmetric Laurent
polynomial (a Schur polynomial times a monomial of modulus one).
For fixed $n$, the absolute value of the quotient is bounded uniformly
in $x$ by a polynomial in $m_n$, using the Schur dimension formula.
These polynomial bounds are summable against the Gaussian Fourier weights
for $t\geq1$. The smallest increase in the exponent relative to the
consecutive frequencies is
$(2n+1)^2-(2n-1)^2=8n$, obtained by replacing $n-1$ with $n$.
Consequently the nonleading terms in \eqref{matlemma} contribute a
uniform relative error $O_n(e^{-8\pi^2nt})$ for pairwise distinct $x$.
Substitution in \eqref{step100} gives, as $t\to\infty$,
\bea\label{step101}
\tilde{\rho}^{(2n)}_t(x)
&=&2^{2n(n-1)}\pi^n(2n-1)!!\,e^{-\lambda_0(2n)t}\nonumber\\
&&\quad\times\prod_{k<\ell}^{2n}|\sin\pi(x_k-x_\ell)|
 \left(1+O_n(e^{-8\pi^2nt})\right).
\eea
Here $\lambda_0(2n)=\pi^2\bigl(n+\frac43n(n^2-1)\bigr)$,
as required by the non-collision exponent of \cite{hobson1996}.
By \eqref{estrmod}, the same leading asymptotic holds for the ordinary
$2n$-point intensity under the even maximal entrance law. Indeed, the
relative remainder from \eqref{estrmod} is
$O_n(e^{-\pi^2(2n+1)^2t})$, smaller than the Fourier error in
\eqref{step101}. In particular, the asymptotic can be written in a form
highlighting the decay of correlations between pairs:
\bea\label{nd}
\frac{\rho^{(2n)}_t(x)}{\prod_{k=1}^{n}\rho^{(2)}_t(x_{2k-1},x_{2k})}
&=&C_n(x)e^{-\frac43\pi^2n(n^2-1)t}
\left(1+O_n(e^{-8\pi^2t})\right),
\eea
where, writing $\Delta_{2n}(x)=\prod_{i<j}^{2n}|\sin\pi(x_i-x_j)|$,
\[
C_n(x)=2^{2n(n-1)}(2n-1)!!\,
\frac{\Delta_{2n}(x)}{\prod_{k=1}^n\sin\pi(x_{2k}-x_{2k-1})}.
\]
The error estimate in \eqref{nd} is uniform for ordered, pairwise
distinct coordinates, with $n$ fixed; it is governed by the slower
relative Fourier correction to the two-point intensities.
\subsection{Non-colliding Brownian motions on \texorpdfstring{$\T$}{the circle}: the Pfaffian formula
for the transition density}
Consider $2n$ independent Brownian motions started from distinct positions
$0<y_1<\cdots<y_{2n}<1$, and write $y=(y_1,\ldots,y_{2n})$.
As in \eqref{q2n}, $Q_t^{(2n)}(x\mid y)$ denotes the unlabelled
(sub-probability) transition density on the ordered chamber
$0<x_1<\cdots<x_{2n}<1$ for paths with no collisions up to time $t$.
To compute this density we let the particles annihilate on collision.
Let $u^y$ solve \eqref{upde} with $\Phi=1$ and the initial condition
$u_0^y(a,b)=(-1)^{\sum_{j=1}^{2n}\ind\{y_j\in\pi(a,b)\}}$.
To distinguish the kernel used here from the mixed derivative $\phi_t$
in Section 2.2, set
\[
\psi_t(a,b\mid y):=-\frac14\,\partial_a\partial_b u_t^y(a,b),
\qquad a<b<a+1,\quad t>0.
\]
The factor $-1/4$ is the one appearing in the endpoint-differentiation
identity \eqref{moden}. Indeed, in the sense of distributions on the
fundamental domain $F_2$ of \eqref{qsol},
\[
-\frac14\partial_a\partial_b u_0^y
=\sum_{1\leq k<\ell\leq2n}(-1)^{k+\ell+1}
\bigl[\delta_{(y_k,y_\ell)}+\delta_{(y_\ell,y_k+1)}\bigr].
\]
Using \eqref{qsol}, the identity
$\partial_{x_1}\partial_{x_2}q_t^{(2)}(x\mid(a,b))
=\partial_a\partial_b q_t^{(2)}(x\mid(a,b))$
from \eqref{wh}, and integration by parts, we obtain
\begin{align}
\psi_t(x_1,x_2\mid y)
&=\sum_{1\leq k<\ell\leq2n}(-1)^{k+\ell+1}
\bigl[q_t^{(2)}((x_1,x_2)\mid(y_k,y_\ell))
+q_t^{(2)}((x_1,x_2)\mid(y_\ell,y_k+1))\bigr]\notag\\
&=\sum_{1\leq k<\ell\leq2n}(-1)^{k+\ell+1}
Q_t^{(2)}((x_1,x_2)\mid(y_k,y_\ell)),
\qquad 0<x_1<x_2<1.\label{phitd}
\end{align}
Here $q_t^{(2)}$ is the labelled non-collision density on the covering
space, whereas $Q_t^{(2)}$ includes the two possible cyclic label
assignments on the circle. For the Pfaffian below we extend $\psi_t$
by skew-symmetry, setting $\psi_t(b,a\mid y)=-\psi_t(a,b\mid y)$
for $a<b$ and $\psi_t(a,a\mid y)=0$. The boundary terms in the integration by
parts vanish since both $q_t^{(2)}$ and $u_0^y-1$ have zero
traces on the two collision faces, and the contributions at the
periodic cut cancel.

Since there are initially exactly $2n$ particles, the modified density
\eqref{moden} agrees with the $2n$-point intensity, which in turn is
$Q_t^{(2n)}$ by \eqref{q2n}. Applying the Pfaffian identity of Lemma
\ref{pfafflemma} and endpoint differentiation \eqref{moden} thus gives
\bea\label{q2n_1}
Q_t^{(2n)}(x\mid y)
=\pf\bigl(\psi_t(x_i,x_j\mid y)\bigr)_{1\leq i,j\leq2n},
\qquad 0<x_1<\cdots<x_{2n}<1.
\eea
The entries of this Pfaffian kernel depend on \emph{all} the initial
positions $y_1,\ldots,y_{2n}$. Formula \eqref{q2n_1} is a representation
of the transition density, not an assertion that the non-colliding
particle system is a Pfaffian point process.

For comparison, consider the winding-number determinant formula
\bea\label{eq: Q^(2n) det}
Q_t^{(2n)}(x\mid y)
=\sum_{r\in\Z^{2n}}(-1)^{\sum_{i=1}^{2n}r_i}
\det\bigl[p_t(x_i-y_j+r_i)\bigr]_{i,j=1}^{2n},
\eea
where $p_t$ is the transition density of Brownian motion on $\R$.
The corresponding expression for vicious walkers on the discrete ring
appears in \cite{grigoriev}. The continuum formula is also consistent
with the non-collision transition densities of \cite{hobson1996}.
Appendix \ref{app_2} gives a short direct proof that
\eqref{q2n_1} and \eqref{eq: Q^(2n) det} coincide.

\noindent
\textbf{Remarks.}
\begin{enumerate}
\item For any $\theta\in[0,1]$ and a deterministic initial
configuration of exactly $2n$ particles, the $2n$-point intensity at
time $t$ is the same $Q_t^{(2n)}$. Indeed, the event that all $2n$
particles remain at time $t$ is precisely the event that no reaction
has occurred, and is therefore independent of $\theta$.
\item Although \eqref{q2n_1} looks different from the determinant
representations, Appendix \ref{app_2} shows that its kernel factors
through the antiperiodic one-particle heat kernel. The probabilistic
feature of \eqref{phitd} is that each matrix entry is an alternating
sum of two-particle non-collision densities.
\end{enumerate}

\section{Proofs}\label{prfs}
\textbf{Notation.}
$V_{\T}^n=\{x\in\R^n:0\leq x_1\leq\cdots\leq x_n<1\}$ is the $n$-cell within the circle.

$V_{\R}^n=\{x\in\R^n:x_1<\cdots<x_n<x_1+1\}$ is the open periodic
$n$-cell, with closure $\overline{V_{\R}^n}$. When evaluating
functions on a face at positive times we use their boundary traces.

For $f: V^{2n}_{\R} \to \R$ we define a shifted function $\tau f:V^{2n}_{\R} \to \R$ by
\begin{equation}
\tau f (x_1, x_2 , \ldots, x_{2n}) := f(x_2,x_3,\ldots,x_{2n},1+x_1).
\end{equation}
For the spin expectations $h^{(2n)}$ defined below, and hence for their
heat-equation solutions $u^{(2n)}$, we have
\begin{equation} \label{tau2}
\tau^2 h^{(2n)}=h^{(2n)},\qquad \tau^2 u^{(2n)}=u^{(2n)}.
\end{equation}
Indeed, two cyclic shifts return the same union of alternating arcs on the
circle. This is a property of these functions, not of an arbitrary function
on $V^{2n}_{\R}$. The case $n=1$ of the boundary hierarchy is specified
separately below.
\subsection{Proof of Theorem \ref{t1}.}
For $n\geq1$, $x\in V_{\T}^{2n}$ and $\mu\in\M_s(\T)$, define the duality functions by
\begin{equation} \label{dualityfn}
H^{(2n)}( \mu, x) = (-\theta)^{\sum_i \mu(x_{2i-1},x_{2i})}.
\end{equation}
Following the strategy in Section~3.2 of \cite{TZ}, we will identify the expectations
$\E[H^{(2n)}(X_t,x)]$ using solutions to certain heat equations in the variables $t, x$. We pose these equations on the lifted chamber $V^{2n}_{\R}$.
The relative interiors of the boundary faces are
\[
F^{2n}_k = \{x \in \overline{V^{2n}_{\R}}: x_k=x_{k+1},\ \text{all other gaps positive}\},\quad 1\leq k<2n,
\]
 where the gaps include $x_1+1-x_{2n}$, and
 \[
 F^{2n}_{2n}=\{x\in\overline{V^{2n}_{\R}}:x_{2n}=1+x_1,\ x_1<\cdots<x_{2n}\}.
 \]

We consider, for $n \geq 1$,  the solutions to the equations
\begin{equation}  \label{unpde}
\left\{ \begin{array}{rcll}
\partial_t u^{(2n)} & = & \frac12 \Delta u^{(2n)} & \mbox{on $(0,\infty) \times V^{2n}_{\R}$,} \\
u^{(2n)}_t (x)  & = & u^{(2n-2)}_t (x^{k,k+1}) &  \mbox{for $x \in F^{2n}_k$, $1 \leq k \leq 2n-1$} \\
u^{(2n)}_t(x) & = & \tau u^{(2n-2)}_t(x^{1,2n}) &  \mbox{for $x \in F^{2n}_{2n}$,}
\end{array} \right.
\end{equation}
where $x^{i,j}$ denotes the vector with coordinates
$x_i,x_j$ removed (the boundary recursion is understood for $n\geq2$).
The initial condition, for almost every $x\in V^{2n}_{\R}$, is
$u^{(2n)}_t(x)\to u^{(2n)}_0(x)$ as $t\downarrow0$, where
\begin{equation} \label{unIC}
u^{(2n)}_0(x)  =   (-\theta)^{X_0(\pi(x_1,x_2))+ \ldots + X_0(\pi(x_{2n-1},x_{2n}))} \quad
\mbox{for $x\in V^{2n}_{\R}$.}
\end{equation}
For $n=1$ and $t>0$ we prescribe separately
\[
u^{(2)}_t(x,x)=1,\qquad u^{(2)}_t(x,x+1)=\Phi,
\]
so that $u^{(2)}=u$ from \eqref{upde}--\eqref{uIC}; in particular
we do not interpret $\tau u^{(0)}$ as the ordinary shift of a scalar.

For completeness, uniqueness of the bounded solutions to this hierarchy
follows inductively from the stopped Brownian (Feynman--Kac)
representation, as in \cite{TZ}. Let $B$ be a $2n$-dimensional Brownian
motion started at an interior point of the chamber and let $T$ be its
first exit time. A bounded solution at $(t,x)$ is determined by its
initial value on $\{T>t\}$ and its prescribed face value at
$(t-T,B_T)$ on $\{T\leq t\}$. An exit through the intersection of
two distinct faces has probability zero: such intersections require two
independent linear constraints on Brownian motion and are polar. Thus
no boundary data on higher-codimension intersections are required.
For the initial term one may stop at $t-\epsilon$ and let
$\epsilon\downarrow0$. The killed transition densities are dominated
by an integrable Gaussian for $0<\epsilon<t/2$, so the almost
everywhere initial limit suffices by dominated convergence.
The existence of the solutions identified in Lemma \ref{pdelemma} below,
together with this representation, gives uniqueness among bounded
classical solutions in the interior with the stated traces on the
relative interiors of the faces. For the spin expectations, continuity on the whole closed chamber
at each positive time also follows by dominated convergence, since
there is almost surely no particle at any of the fixed endpoints.

\begin{lemma} \label{pdelemma}
For the process $(X_t)$ starting from deterministic $X_0 \in \M_{s}(\T)$
the expectations satisfy the following identity, where we take
the continuous extension in the spatial variables at positive times
and the prescribed spin values at time zero:
\begin{equation} \label{duality}
\E[ H^{(2n)}(X_t, x)] = u^{(2n)}_t(x)  \quad \mbox{for $t \geq 0$ and $x \in V^{2n}_{\T}$ and $n \geq 1$}.
\end{equation}
\end{lemma}

\begin{lemma} \label{pfafflemma}
Suppose $\Phi\in\{-1,1\}$ (for nonempty initial data this corresponds to $\theta=1$). For all $n\geq1$, $t>0$ and $x\in V^{2n}_{\R}$
\begin{equation} \label{pfaffidentity0}
u^{(2n)}_t(x) = \pf \left(u^{(2)}_t(x_i,x_j) : 1\leq i<j \leq 2n\right).
\end{equation}
Next, suppose $\Phi\in(-1,1)$. For all $n\geq1$, $t>0$ and $x\in V^{2n}_{\R}$
\begin{equation} \label{pfaffidentity}
u^{(2n)}_t(x) \pm \tau u^{(2n)}_t(x) = (1\pm\Phi)^{1-n} \pf \left(u^{(2)}_t(x_i,x_j) \pm \tau u^{(2)}_t(x_i,x_j): 1\leq i<j \leq 2n\right).
\end{equation}
Both identities also hold at $t=0$ for almost every $x$ in the chamber.
\end{lemma}

We prove these lemmas below and now deduce Theorem \ref{t1}.
For $\Phi\in(-1,1)$, averaging the two identities in
Lemma \ref{pfafflemma} yields
\[
\begin{aligned}
u_t^{(2n)}(y)={}&\frac{1+\Phi}{2}\,
\pf\bigl(K_t^+(y_i,y_j)/(1+\Phi):1\leq i<j\leq2n\bigr)\\
&+\frac{1-\Phi}{2}\,
\pf\bigl(K_t^-(y_i,y_j)/(1-\Phi):1\leq i<j\leq2n\bigr),
\end{aligned}
\]
where $K_t^\pm$ are defined in \eqref{KPMeqns}.
For $\Phi=\pm1$, the corresponding single-Pfaffian formula is
\eqref{pfaffidentity0}.

It remains to recover the particle intensities by differentiating the
spin expectations. This is local and uses the same distributional
argument as Section 3.3 and Appendix 4.3 of \cite{TZ}. In particular,
with $q=-\theta$ one has
\[
\frac{d}{ds}q^{\ind(s>0)}=-(1+\theta)\delta_0
\quad\hbox{in distributions}.
\]
For pairwise distinct $z_1<\cdots<z_n$ and $t>0$, the resulting
identity, with the limits taken inside the ordered chamber, is
\begin{equation}\label{eq:spin-to-density}
\rho_t^{(n)}(z_1,\ldots,z_n)=
\frac{1}{(1+\theta)^n}
\lim_{\substack{y_{2j-1}=z_j,\;y_{2j}\downarrow z_j\\1\leq j\leq n}}
\left(\prod_{j=1}^n(-\partial_{y_{2j}})\right)u_t^{(2n)}(y).
\end{equation}
Indeed, the negative derivative with respect to a right endpoint
records a particle there with weight $1+\theta$. Shrinking the intervals
removes the remaining spin factors. Positive-time smoothing justifies
the passage from distributional derivatives to densities as in \cite{TZ}.
For a finite initial configuration, absolute continuity also follows by
bounding the intensities by sums of free Brownian transition densities
over choices of initial particles. The argument works for every
$\theta\in[0,1]$ and is independent of the topology of the underlying space.

Each variable occurs exactly once in each term of the Pfaffian expansion.
Applying the negative derivatives in \eqref{eq:spin-to-density} termwise
and letting the endpoints coalesce gives precisely the blocks in
\eqref{derivedformoff} and \eqref{derivedformdiag}, with one factor
$(1+\theta)^{-1}$ per block row. This proves Theorem~\ref{t1}.

\subsection{Proof of Lemma \ref{pdelemma}.}
We can extend the function $\E[ H^{(2n)}(X_t, x)] $ from $x \in V^{2n}_{\T}$ to $x \in \overline{V^{2n}_{\R}}$
by setting
\[
h^{(2n)}_t(x) := \E\left[(-\theta)^{\sum_{i=1}^n X_t(\pi(x_{2i-1},x_{2i}))}\right].
\]

The boundary conditions on $F_k^{2n}$ for $1\leq k<2n$ and the initial
condition \eqref{unIC} follow as on $\R$ \cite{TZ,GPTZ}.
For the PDE in \eqref{unpde}, one can adapt the duality argument
of \cite{TZ} or use discrete approximations as in \cite{GPTZ}.
In Appendix~\ref{appc} we give a direct proof using It\^o's formula
between reactions and the cancellation in conditional expectation
of the reaction jumps. The argument applies locally in the lifted
chamber by choosing the cut in a complementary arc.

For $n=1$ and $t>0$, the additional boundary condition is
\[
h_t^{(2)}(x,x+1)=\E[(-\theta)^{X_t(\T)}]=\Phi.
\]
The first equality holds since almost surely there is no particle at
the fixed endpoint, and the second follows from Lemma~\ref{mart} below.

For $n\geq2$ and $x\in F^{2n}_{2n}$, we have $x_{2n}=1+x_1$, so the two intervals
$\pi(x_1,x_2)$ and $\pi(x_{2n-1},1+x_1)$ share a common endpoint $x_1$.
For each $t>0$ the probability that there is a particle at the fixed
point $x_1$ is zero, and hence $X_t(\pi(x_1,x_2))+ X_t(\pi(x_{2n-1},1+x_1)) = X_t(\pi(x_{2n-1},x_2+1))$
a.s. and the number of intervals can be reduced to $n-1$,
\[
h_t^{(2n)}(x)\big|_{x_{2n}=x_1+1}=
\E\left[(-\theta)^{\sum_{i=2}^{n-1}X_t(\pi(x_{2i-1},x_{2i}))
+X_t(\pi(x_{2n-1},x_2+1))}\right].
\]
On the other hand,
\[
\tau h_t^{(2n-2)}(x^{1,2n})
=h_t^{(2n-2)}(x_3,\ldots,x_{2n-1},x_2+1),
\]
which coincides with the previous formula.
The result $u^{(2n)}=h^{(2n)}$ on $\R_{+}\times V_{\R}^{2n}$ follows by uniqueness.
\qed
\subsection{Proof of Lemma \ref{pfafflemma}.}
The following statement will be useful:
\begin{lemma}\label{mart}
The process defined by $M_t = (-\theta)^{X_t(\T)}$ for $t \geq 0$ is a martingale.
Moreover, for $\theta=1$, $M_t=M_0$ for all $t\geq 0$ a.s.
\end{lemma}
\begin{proof}
At a collision time $\tau$, the particle number drops from $N=X_{\tau-}(\T)$
to $N-2$ with probability $\theta$ and to $N-1$ with probability $1-\theta$.
Thus, with the post-reaction convention,
\[
\begin{aligned}
\E[M_\tau\mid\mathcal F_{\tau-}]
&=\theta(-\theta)^{N-2}+(1-\theta)(-\theta)^{N-1}\\
&=(-\theta)^N=M_{\tau-}.
\end{aligned}
\]
The equality is a polynomial identity, also valid at $\theta=0$ with $0^0=1$.
Since $M$ is bounded and constant between the finitely many reactions, this
proves the martingale property.
For $\theta=1$ (pure annihilation), notice that $(-1)^{X_t(\T)}$ measures the total parity
of the number of particles which is conserved, as the annihilating particles disappear in pairs.
\end{proof}
\subsubsection{\texorpdfstring{$\Phi\in\{\pm1\}$}{Pure annihilation}}
Let us denote
\bea
v^{(2n)}(t,x) := \pf \left(u^{(2)}(t,x_i,x_j): i<j \leq 2n\right) \quad \mbox{for $t \geq 0$ and $x \in V^{2n}_{\R}$.}
\eea
Checking that the Pfaffian $v^{(2n)}$ satisfies
the initial condition (\ref{unIC}) and the equation (\ref{unpde})
along with the boundary conditions on $F_k^{2n}$ for $1\leq k\leq 2n-1$
is identical to the corresponding checks on $\R$.

For $n\geq2$ the extra boundary condition on $F^{2n}_{2n}$ for the Pfaffians follows from
the boundary conditions on $F^{2n}_k$ for $k<2n$ and
the periodicity property:
\begin{equation} \label{periodicity0}
v^{(2n)} = \Phi\tau v^{(2n)},\qquad t>0.
\end{equation}
Here $\Phi=1$ or $-1$ according to whether $X_0(\T)$ is even or odd, respectively.

Indeed,
\begin{eqnarray*}
v^{(2n)}_{t} (x_1,x_2,\ldots, x_{2n-1},1+x_1) & = & \Phi  \tau v^{(2n)}_{t} (x_1,x_2,\ldots, x_{2n-1},1+x_1)
\quad \mbox{using (\ref{periodicity0})}\\
& = & \Phi  v^{(2n)}_{t}(x_2,x_3,\ldots, x_{2n-1},1+x_1,1+x_1) \\
& = & \Phi v^{(2n-2)}_{t}(x_2,x_3,\ldots, x_{2n-1}) \quad \mbox{using b. c. at $F^{2n}_{2n-1}$.}\\
& = & \tau v^{(2n-2)}_{t} (x^{1,2n})
\quad \mbox{using (\ref{periodicity0})}
\end{eqnarray*}
The fact that $\Phi^2=1$ is used at the last step.
To verify that the Pfaffians satisfy the periodicity condition (\ref{periodicity0}) let us expand the Pfaffian using the cofactor expansion \eqref{eq: Pfaffian recursion} (fermionic Wick's theorem): to start, notice that $v^{(2)}=u^{(2)}$ satisfies the periodicity, see the remark below.
Then
\beast
\tau v^{(2n)}_t(x)=v^{(2n)}_t(x_2, \ldots, x_{2n},x_1+1)
=\sum_{k=2}^{2n} (-1)^k v_t^{(2)}(x_k,x_1+1)v_t^{(2n-2)}(x^{1,k})\\
=\Phi \sum_{k=2}^{2n} (-1)^k v_t^{(2)}(x_1,x_k)v_t^{(2n-2)}(x^{1,k})=\Phi v_t^{(2n)}(x),
\eeast
which is equivalent to \eqref{periodicity0}, since $\Phi^2=1$.
The cofactor expansion was used in the second and fourth steps, and the cyclic symmetry of $v^{(2)}$ in the third step.

Finally, for $n\geq2$, let us record one more form of the extra boundary condition, which will be used below:
\bea\label{ffbc}
v^{(2n)}_{t} (x_1,x_2,\ldots, x_{2n-1},1+x_1) =\tau v^{(2n-2)}_{t} (x^{1,2n}) =\Phi v^{(2n-2)}_{t} \left(x^{1,2n}\right),
\eea
where $\Phi=\pm1$. The cyclic symmetry \eqref{periodicity0} was used at the last step.

{\bf Remark.} For $t>0$, the duality functions satisfy the cyclic symmetry:
\[
\begin{aligned}
\tau h_t^{(2n)}(x)
&=\E\!\left[(-1)^{X_t(\pi(x_2,x_3))+\cdots+X_t(\pi(x_{2n},x_1+1))}\right]\\
&=\E\!\left[(-1)^{X_t(\T)}(-1)^{X_t(\pi(x_1,x_2))+\cdots+X_t(\pi(x_{2n-1},x_{2n}))}\right]\\
&=(-1)^{X_0(\T)}h_t^{(2n)}(x)=\Phi h_t^{(2n)}(x),
\end{aligned}
\]
where we have used the absence of particles at the fixed endpoints at positive
time and the parity conservation in Lemma~\ref{mart}.

\subsubsection{\texorpdfstring{$\Phi\in(-1,1)$}{Mixed reactions}}\label{sec:mixed}
In general the single Pfaffian in \eqref{pfaffidentity0} fails to satisfy
the boundary condition on $F_{2n}^{2n}$. We therefore consider the two
linear combinations
\[
u^{(2n)}_{\pm} := \frac{1}{1 \pm \Phi} \left( u^{(2n)} \pm \tau u^{(2n)} \right).
\]
By \eqref{tau2}, they satisfy the cyclic symmetry
\[
\tau u_\pm^{(2n)}=\pm u_\pm^{(2n)}.
\]
The lemma can be restated as
\begin{equation} \label{newpfaff}
u^{(2n)}_{\pm}(t,x) =  v^{(2n)}_{\pm}(t,x) := \pf \left(u^{(2)}_{\pm}(t,x_i,x_j): i<j \leq 2n\right) \quad \mbox{for $t>0$ and $x \in V^{2n}_{\R}$.}
\end{equation}
The method is the same as above: we will check both sides of the identity (\ref{newpfaff})
solve the same set of differential equations.

Starting from (\ref{unpde}), for $n\geq2$ the shifted function $\tau u^{(2n)}$ solves
\begin{equation}  \label{tauunpde}
\left\{ \begin{array}{rcll}
\partial_t \tau u^{(2n)} & = & \frac12 \Delta \tau u^{(2n)} & \mbox{on $(0,\infty) \times V^{2n}_{\R}$,} \\
\tau u^{(2n)}_t (x)  & = & \tau u^{(2n-2)}_t (x^{k,k+1}) &  \mbox{for $x \in F^{2n}_k$, $1 \leq k \leq 2n-1$} \\
\tau u^{(2n)}_t(x) & = & u^{(2n-2)}_t(x^{1,2n}) &  \mbox{for $x \in F^{2n}_{2n}$.}
\end{array} \right.
\end{equation}
Thus the linear combinations solve
\begin{equation}  \label{pmunpde}
\left\{ \begin{array}{rcll}
\partial_t u^{(2n)}_{\pm} & = & \frac12 \Delta u^{(2n)}_{\pm} & \mbox{on $(0,\infty) \times V^{2n}_{\R}$,} \\
u^{(2n)}_{\pm}(t,x)  & = &  u^{(2n-2)}_{\pm} (t,x^{k,k+1}) &  \mbox{for $x \in F^{2n}_k$, $1 \leq k \leq 2n-1$} \\
u^{(2n)}_{\pm} (t,x) & = & \pm u^{(2n-2)}_{\pm} (t,x^{1,2n}) &  \mbox{for $x \in F^{2n}_{2n}$}
\end{array} \right.
\end{equation}
where
$u^{(2)}_{\pm}(t,x,x)=u^{(0)}_t\equiv1$ and $u^{(2)}_{\pm}(t,x,x+1)=\pm1$
for $t>0$ and $x\in\R$.
The initial condition is
\bea\label{iicc}
u^{(2n)}_{\pm}(0,x)=\frac{(-\theta)^{X_0(\pi(x_1,x_2))+ \ldots + X_0(\pi(x_{2n-1},x_{2n}))}
\pm
(-\theta)^{X_0(\pi(x_2,x_3))+ \ldots + X_0(\pi(x_{2n},x_{1}+1))}
}{1\pm \Phi},
\eea

for almost every $x \in V^{2n}_{\R}$.
Now we examine the right-hand side of \eqref{newpfaff}.
Note when $n=1$ then $v^{(2)}_{\pm} = u^{(2)}_{\pm} $ by definition.
The two-particle kernels $u_\pm^{(2)}$ satisfy the boundary conditions of
the pure-annihilation case with $\Phi=\pm1$, respectively. Hence the Pfaffian construction
used in the $\Phi=\pm1$ case, including its cyclic boundary condition,
applies to the hierarchy \eqref{pmunpde}; it proves that
$v^{(2n)}_\pm$ solves the same PDE and face conditions as
$u^{(2n)}_\pm$. Uniqueness then identifies them once the initial
data are checked. To finish the proof, we need
to check that this Pfaffian also satisfies the initial condition (\ref{iicc}):
\bea\label{iicc2}
\frac{(-\theta)^{\sum_{k=1}^{n}X_0(\pi(x_{2k-1},x_{2k}))}
\pm
(-\theta)^{\sum_{k=1}^n X_0(\pi(x_{2k},x_{2k+1}))}
}{1\pm \Phi}
\nonumber\\
=
\pf \left(
\frac{(-\theta)^{X_0(\pi(x_{i},x_{j}))}
\pm
(-\theta)^{X_0(\pi(x_{j},x_{i}+1))}}
{1\pm \Phi},1\leq i<j\leq 2n\right)
\eea
where $x_{2n+1}:=x_1+1$.

It suffices to check \eqref{iicc2} for $0<x_1<\cdots<x_{2n}<1$ away from
initial particle positions: both sides have the same cyclic symmetry, and
simultaneous integer translation and cyclic shifts extend the identity
almost everywhere to the covering chamber.
Define $a(x)=(-\theta)^{X_0[0,x)}$, $x\in[0,1]$, so $a(1)=\Phi$.
For $\theta>0$, we have
$(-\theta)^{X_0(x,y)}=a(y)/a(x)$ for $0<x<y<1$ away from initial particle positions;
the complementary-arc spin is $\Phi a(x)/a(y)$.
Thus the factor $\Phi$ appears \emph{only after} this change of
variables. Set $a_i=a(x_i)$. For the plus sign, \eqref{iicc2} follows from the algebraic
identity
\begin{equation}\label{claim2}
\begin{aligned}
\frac{1}{1+\Phi}\left(\prod_{k=1}^{n}\frac{a_{2k}}{a_{2k-1}}
+\Phi\prod_{k=1}^{n}\frac{a_{2k-1}}{a_{2k}}\right)
=\pf\left(\frac{1}{1+\Phi}\left(\frac{a_j}{a_i}+\Phi\frac{a_i}{a_j}\right):
1\leq i<j\leq2n\right).
\end{aligned}
\end{equation}
for any $\Phi \in \mathbb{C}\setminus\{-1\}$ and
$a_1,\ldots,a_{2n}\in\mathbb{C}\setminus\{0\}$.
The minus sign follows by replacing $\Phi$ with $-\Phi$ in the
same identity. At $\theta=0$ the required initial-data equality
follows by continuity in $\theta$ after clearing the nonzero factors
$1\pm\Phi$: each spin is a polynomial in $-\theta$ and $X_0$ is finite.
Dividing both sides of \eqref{claim2} by $\prod_{i=1}^{2n}a_i$ and using
the Pfaffian congruence identity reduces \eqref{claim2} to \eqref{claim3}
in Lemma~\ref{apl} with $\alpha_i=a_i^{-2}$.
Lemma \ref{pfafflemma} is proved.
\qed

\appendix
\section{A useful Pfaffian identity}
\begin{lemma} \label{apl}
Let $\Phi \in \mathbb{C}\setminus\{-1\}, \alpha_k\in \mathbb{C}, 1\leq k\leq 2n$, $n\in \mathbb{N}$. Then
\begin{eqnarray}\label{claim3}
\frac{\left(\alpha_1\alpha_3\ldots \alpha_{2n-1}
+\Phi \alpha_2\alpha_4\ldots \alpha_{2n} \right)}{1+\Phi}
=\mathrm{Pf}\left(\frac{\alpha_i+\Phi\alpha_j}{1+\Phi},1\leq i<j\leq 2n \right).
\end{eqnarray}
\end{lemma}
\begin{proof}
The case $n=1$ is immediate. Assume the identity holds for matrices of size
$2n-2$. Let $A$ be the skew-symmetric $2n\times2n$ matrix with
$A_{ij}=(\alpha_i+\Phi\alpha_j)/(1+\Phi)$ for $i<j$. We use the Pfaffian
cofactor expansion already employed in Section~3.3.1:
\begin{equation}\label{eq: Pfaffian recursion}
\pf(A)=\sum_{j=2}^{2n}(-1)^j A_{1j}\pf(A_{\hat 1\hat j}),
\end{equation}
where $A_{\hat 1\hat j}$ is obtained by deleting rows and columns $1,j$.

Applying this relation and the induction hypothesis, pair the summands
$j=2k$ and $j=2k+1$, $1\leq k\leq n-1$, leaving $j=2n$ unpaired.
Set
\[
\begin{aligned}
U_k&=\prod_{r=1}^{k-1}\alpha_{2r}
       \prod_{r=k+1}^{n-1}\alpha_{2r+1},&
V_k&=\prod_{r=1}^{k-1}\alpha_{2r+1}
       \prod_{r=k+1}^{n}\alpha_{2r}.
\end{aligned}
\]
Empty products are understood to be one. After multiplication by
$(1+\Phi)^2$, the paired contribution is
\[
\begin{aligned}
T_k={}&(\alpha_1+\Phi\alpha_{2k})(\alpha_{2k+1}U_k+\Phi V_k)\\
&-(\alpha_1+\Phi\alpha_{2k+1})(\alpha_{2k}U_k+\Phi V_k)\\
={}&(\alpha_{2k+1}-\alpha_{2k})(\alpha_1U_k-\Phi^2V_k).
\end{aligned}
\]
Write $L=\prod_{r=1}^{n-1}\alpha_{2r+1}$ and
$R=\prod_{r=1}^{n-1}\alpha_{2r}$. Successively replacing odd-indexed
factors by even-indexed ones (and conversely) gives the telescoping sums
\[
\begin{aligned}
\sum_{k=1}^{n-1}(\alpha_{2k+1}-\alpha_{2k})U_k&=L-R,\\
\sum_{k=1}^{n-1}(\alpha_{2k+1}-\alpha_{2k})V_k&=\alpha_{2n}(L-R).
\end{aligned}
\]
The final summand, corresponding to $j=2n$, contributes
$(\alpha_1+\Phi\alpha_{2n})(R+\Phi L)$. Consequently,
\[
\begin{aligned}
(1+\Phi)^2\pf(A)
&=(\alpha_1-\Phi^2\alpha_{2n})(L-R)
 +(\alpha_1+\Phi\alpha_{2n})(R+\Phi L)\\
&=(1+\Phi)(\alpha_1L+\Phi\alpha_{2n}R).
\end{aligned}
\]
Dividing by $(1+\Phi)^2$ gives \eqref{claim3} and completes the induction.
\end{proof}

\section{Equivalence of the Pfaffian and determinant formulas for the
transition density \texorpdfstring{$Q_t^{(2n)}(x\mid y)$}{Q}}\label{app_2}
\begin{lemma}
For $0<x_1<\cdots<x_{2n}<1$ and $0<y_1<\cdots<y_{2n}<1$,
formulas \eqref{q2n_1} and \eqref{eq: Q^(2n) det} coincide.
\end{lemma}

\begin{proof}
Introduce the antiperiodic one-particle heat kernel
\[
h_t(z):=\sum_{r\in\Z}(-1)^r p_t(z+r),\qquad t>0,
\]
whose series converges absolutely. First consider two particles. By
part (i) of the main theorem of \cite{hobson1996}, rescaled to a
circle of circumference one, the labelled non-collision transition
density $q_t^{(2)}$ is a sum of two-by-two heat-kernel determinants
over winding numbers with even total winding. The unlabelled density
is the sum of the two cyclic contributions
\[
Q_t^{(2)}((x_i,x_j)\mid(y_k,y_\ell))
=q_t^{(2)}((x_i,x_j)\mid(y_k,y_\ell))
+q_t^{(2)}((x_i,x_j)\mid(y_\ell,y_k+1)),\quad k<\ell.
\]
In the second contribution, shifting $y_k$ by one interchanges the
winding parity, while exchanging the initial labels supplies a minus
sign. Combining the even and odd winding sums therefore gives
\begin{equation}\label{eq:Q2antiperiodic}
Q_t^{(2)}((x_i,x_j)\mid(y_k,y_\ell))
=h_t(x_i-y_k)h_t(x_j-y_\ell)
-h_t(x_i-y_\ell)h_t(x_j-y_k).
\end{equation}

Define the $2n\times2n$ matrices
\[
H_{ik}:=h_t(x_i-y_k),\qquad
C_{k\ell}:=
\begin{cases}
(-1)^{k+\ell+1},&k<\ell,\\
0,&k=\ell,\\
-C_{\ell k},&k>\ell.
\end{cases}
\]
Let $\Psi_t=(\psi_t(x_i,x_j\mid y))_{i,j=1}^{2n}$.
Using \eqref{phitd} and \eqref{eq:Q2antiperiodic}, we find
\[
(\Psi_t)_{ij}
=\sum_{1\leq k<\ell\leq2n}C_{k\ell}
\bigl(H_{ik}H_{j\ell}-H_{i\ell}H_{jk}\bigr)
=(HCH^{\mathsf T})_{ij}.
\]
The Pfaffian congruence identity now yields
\begin{equation}\label{eq:PfFactorization}
\pf(\Psi_t)=\pf(HCH^{\mathsf T})=\det(H)\,\pf(C).
\end{equation}
In fact $\pf(C)=1$. To see this, let $A$ be the skew-symmetric matrix
with $A_{k\ell}=1$ for $k<\ell$ and put
$D=\operatorname{diag}((-1)^1,\ldots,(-1)^{2n})$.
Then $C=-DAD$, $\pf(A)=1$ by induction along the first row, and
$\det(D)=(-1)^n$. Thus
$\pf(C)=\det(D)\pf(-A)=(-1)^n(-1)^n=1$.

It follows from \eqref{q2n_1} and \eqref{eq:PfFactorization} that
\[
Q_t^{(2n)}(x\mid y)=\det(H).
\]
Finally, expanding the rows of this determinant by multilinearity
and using the absolute convergence of the series defining $h_t$,
\[
\det(H)
=\sum_{r\in\Z^{2n}}(-1)^{\sum_{i=1}^{2n}r_i}
\det\bigl[p_t(x_i-y_j+r_i)\bigr]_{i,j=1}^{2n},
\]
which is exactly \eqref{eq: Q^(2n) det}.
\end{proof}
\section{The differential equation solved by the duality functions.}\label{appc}
Let $(X_t^i:i\in I_t)$ be the coalescing--annihilating Brownian
particles on $\T$ with parameter $\theta\in[0,1]$. As in Section 1,
$\eta_t=\sum_{i\in I_t}\delta_{X_t^i}$ denotes their \emph{right-continuous},
post-reaction empirical measure. At a reaction time $\tau$ we write
$\eta_{\tau-}$ for the pre-reaction limit (which has a double atom at
the collision site) and $\eta_\tau$ for the post-reaction configuration.
We extend the spin observable below to all finite integer-valued
counting measures, so that it is defined at such pre-reaction limits.

Define the duality function $H$ for finite integer-valued counting
measures $\eta$ on $\T$ and $y=(y_1,\ldots,y_{2m})$ by
\begin{equation} \label{Hfunction}
H(\eta,y) = (-\theta)^{\eta(S(y))} \quad \mbox{where} \quad S(y) = \bigcup_{j=1}^m (y_{2j-1},y_{2j}).
\end{equation}
Abusing notation we also define $H: V^{n}_{\T} \times V^{2m}_{\T} \to [-1,1]$ by
$H(x,y) = H(\sum \delta_{x_i},y)$.

\begin{theorem}\label{thmpde} The function $u$ defined by $u(t,y):=\E[H(\eta_t,y)]$ solves $\partial_t u = \frac12 \Delta_y u$ for $t>0$ and $y$ in the interior of $V^{2m}_{\T}$.
\end{theorem}

\begin{proof}
We first prove the weak form of the heat equation, namely $\partial_t (u(t),\phi) = \frac12 (u(t), \Delta \phi)$ for $t > 0$ and all
test functions $\phi\in C_c^\infty(\operatorname{int}V^{2m}_{\T})$.
Here the pairing is $(u(t),\phi)=\int u(t,y)\phi(y)\,dy$. Interior
parabolic regularity gives a smooth representative of a weak solution.
At any fixed positive time, almost surely no reaction occurs and no particle
lies at a prescribed endpoint; dominated convergence thus gives continuity
of $u(t,y)$ in the interior. The smooth representative is therefore $u$ itself.

Define $H_{\phi}(\eta) = \int H(\eta,y) \phi(y) dy$ so that $(u(t),\phi) = \E [H_{\phi}(\eta_t)]$.
The key lemma, which we prove at the end of this section, identifies the Laplacian of $H_\phi$.
\begin{lemma} \label{Hlemma}
\begin{enumerate}
\item[(i)] $\Delta_x H(x,y)=\Delta_y H(x,y)$ in the sense of distributions in the interior of $V^n_{\T}\times V^{2m}_{\T}$.
\item[(ii)] For $\phi\in C_c^\infty(\operatorname{int}V^{2m}_{\T})$,
the map $x\mapsto H_\phi(x)$ is $C^2$ in the interior of $V^n_{\T}$ and
$\Delta H_\phi=H_{\Delta\phi}$ there.
\end{enumerate}
\end{lemma}
We prove Theorem~\ref{thmpde} first for a fixed finite initial configuration, as required for
the main theorem. For entrance laws with almost surely finitely many
particles at every positive time, the same argument can be applied
after conditioning on the configuration at any fixed time $\epsilon>0$,
giving the weak equation on $(\epsilon,\infty)$ and hence on $(0,\infty)$.

Let $0=\tau_0<\tau_1<\cdots<\tau_J$ be the reaction times;
$J\leq\eta_0(\T)$ since the number of particles decreases at every reaction. For each such time we claim
\begin{equation}\label{claim0}
\E\!\left[H_\phi(\eta_{\tau_k})-H_\phi(\eta_{\tau_k-})
\mid\mathcal F_{\tau_k-}\right]=0,
\end{equation}
where the sigma-field just before the reaction includes the colliding
particle positions but not the independent reaction choice.
Write $Z$ for the collision site. For each pre-reaction configuration, the
set of $y$ for which $Z$ is an endpoint of $S(y)$ has Lebesgue measure zero.
For all other $y$, if $Z\notin S(y)$, the spin does not change. If $Z\in S(y)$,
put $r:=\eta_{\tau_k-}(S(y))\geq2$. Writing $q=-\theta$, the conditional
post-reaction spin is
\[
\theta q^{r-2}+(1-\theta)q^{r-1}
=q^{r-2}\bigl(\theta+(1-\theta)q\bigr)=q^r.
\]
This is a polynomial identity, valid also at $\theta=0$ with $0^0=1$.
Integrating against $\phi(y)$ proves \eqref{claim0}.

Between reactions the particle coordinates evolve as independent
Brownian motions. Lemma \ref{Hlemma} and It\^o's formula on each
of the finitely many reaction-free intervals, stopped at time $t$,
therefore give
\[
\begin{aligned}
\E[H_\phi(\eta_t)]-\E[H_\phi(\eta_0)]
&=\frac12\E\int_0^t\Delta_x H_\phi(\eta_s)\,ds
+\E\sum_{k=1}^J\ind(\tau_k\leq t)
\bigl(H_\phi(\eta_{\tau_k})-H_\phi(\eta_{\tau_k-})\bigr)\\
&=\frac12\int_0^t\E[H_{\Delta\phi}(\eta_s)]\,ds.
\end{aligned}
\]
The sum of jumps is integrable since $J\leq\eta_0(\T)$ is bounded by
a deterministic constant. Its expectation is zero by \eqref{claim0},
since $\{\tau_k\leq t\}\in\mathcal F_{\tau_k-}$. The passage to the reaction times after localization (in each reaction-free interval) is justified
by the continuity of $H_\phi$ on configurations with coinciding particles
and the uniform bounds $|H_\phi|\leq\|\phi\|_1$ and
$|\Delta H_\phi|=|H_{\Delta\phi}|\leq\|\Delta\phi\|_1$.
This is the integral form of the weak heat equation and completes the proof.
\end{proof}

\begin{proof} (Of Lemma \ref{Hlemma}.) First, for fixed $y \in  V^{2m}_{\T}$, as a distribution on $\T$ we have
\[
\partial_x (-\theta)^{\I(x \in S(y))} = (1+\theta) \sum_{k=1}^{2m} (-1)^{k} \delta_{y_k}(x).
\]
Therefore  in the sense of distributions on $V^{n}_{\T} \times V^{2m}_{\T}$
\[
\Delta_x H(x,y) = (1+\theta) \sum_{i=1}^n
\sum_{k=1}^{2m} (-1)^{k} \delta'_{y_k}(x_i) \prod_{j \neq i}^n (-\theta)^{ \I(x_j \in S(y))}
\]
where $\delta'_z(x)$ is the derivative of a delta function at $z$ as a distribution in $x$.

Similarly
\[
\partial_{y_1} H(x,y) = \sum_{i=1}^n (1+\theta) \delta_{x_i}(y_1)  \prod_{j \neq i}^n (-\theta)^{ \I(x_j \in S(y))}.
\]
For the second distributional derivative, note that the function
$y_1\mapsto\prod_{j\neq i}^n(-\theta)^{\I(x_j\in S(y))}$ is constant in a
neighbourhood of $y_1=x_i$ (the $x_j$ are distinct), so that the usual
cross terms when differentiating a product twice are absent. Thus
\[
\partial^2_{y_1} H(x,y) = \sum_{i=1}^n (1+\theta) \delta'_{x_i}(y_1)  \prod_{j \neq i}^n (-\theta)^{\I(x_j \in S(y))}.
\]
Similarly, differentiating in $y_2, \ldots, y_{2m}$ gives
\[
\Delta_y H(x,y) = (1+\theta) \sum_{i=1}^n
\sum_{k=1}^{2m} (-1)^{k+1} \delta'_{x_i}(y_k) \prod_{j \neq i}^n (-\theta)^{ \I(x_j \in S(y))}.
\]
Noting that  $\delta'_{x}(y) = - \delta'_{y}(x)$ as distributions on  $\R^2$, we have
 $\Delta_x H(x,y)  = \Delta_y H(x,y)$ in the sense of distributions on $V^{n}_{\T} \times V^{2m}_{\T}$.

To prove the classical identity $\Delta H_\phi=H_{\Delta\phi}$, first
consider the distributional Laplacian $\Delta H_\phi$ in the interior
of $V_{\T}^n$. For every smooth compactly supported test function $\psi$,
\[
\begin{aligned}
(\Delta H_\phi,\psi)&=(H_\phi,\Delta\psi)
=\iint \Delta\psi(x)H(x,y)\phi(y)\,dx\,dy\\
&=\iint \psi(x)H(x,y)\Delta\phi(y)\,dx\,dy
=(H_{\Delta\phi},\psi),
\end{aligned}
\]
using the distributional identity in part (i). Thus
$\Delta H_\phi=H_{\Delta\phi}$ in the sense of distributions.

For any bounded measurable $g$ on $V_{\T}^{2m}$, set
$H_g(x):=\int H(x,y)g(y)\,dy$. The same formula applies to labelled
configurations with coinciding particles. For $x,\bar x\in\T^n$,
put $\epsilon:=\max_j d_{\T}(x_j,\bar x_j)$. Then $H(x,y)=H(\bar x,y)$ on
\[
A_\epsilon(x):=\{y:\min_{i,j}d_{\T}(y_i,x_j)>\epsilon\},
\]
since no interval endpoint is crossed when a particle is moved from
$x_j$ to $\bar x_j$ along a shortest arc. The complement has volume at
most $4mn\epsilon$, by summing the bounds for the $2mn$ pairs of
coordinates. Hence, for $0\leq\theta\leq1$,
\[
|H_g(x)-H_g(\bar x)|\leq 2\|g\|_\infty\int_{A_\epsilon(x)^c}dy
\leq 8mn\|g\|_\infty\epsilon.
\]
Taking $g=\phi$ and $g=\Delta\phi$ proves Lipschitz continuity of both
$H_\phi$ and $H_{\Delta\phi}$, including continuity at coinciding particle
positions. In particular, $H_{\Delta\phi}$ is locally H\"older continuous
with every exponent $0<\alpha<1$. Interior elliptic regularity for the
Poisson equation $\Delta H_\phi=H_{\Delta\phi}$ gives a
$C^{2,\alpha}_{\rm loc}$ representative of $H_\phi$. Since the original
integral expression for $H_\phi$ is continuous, it coincides with this
representative everywhere. The distributional equation therefore holds
classically. For labelled configurations the calculation in part (i) is local in the
$x$ coordinates and applies in any circle chart with distinct particles.
The same regularity argument thus applies across the coordinate cut at $0$,
which is not a collision boundary.
\end{proof}
{\bf Remark.} The proof of Lemma \ref{Hlemma} is valid for any $\theta\in\C$,
with the bound $|H|\leq\max(1,|\theta|)^n$ replacing $|H|\leq1$.
The identification of $\theta$ with the annihilation probability is only used
in the proof of Theorem \ref{thmpde}.

\section*{Acknowledgements}
O.Z. would like to thank the Institut des Hautes \'Etudes Scientifiques
(IH\'ES) for its hospitality during the preparation of parts of this work.
The authors acknowledge the use of ChatGPT (OpenAI) in the exploration of
alternative proofs, the checking of mathematical arguments, and the
preparation and revision of the manuscript. The authors take full
responsibility for the mathematical content of the paper.

\bibliographystyle{abbrv}
\bibliography{ring_bib}
\end{document}